\documentclass[11pt,twoside,a4paper]{amsart}
\usepackage{amsmath,amssymb,amsthm}
\usepackage{amsfonts}
\usepackage{mathrsfs}
\usepackage{hyperref}
\usepackage{mathtools}
\usepackage[usenames,dvipsnames]{color}

\usepackage[nameinlink,capitalise]{cleveref}
\usepackage[marginratio=1:1,height=8.7in,width=6.2in,tmargin=1.15in]{geometry}
\usepackage{enumerate,enumitem}

\newtheorem{Thm}{Theorem}[section]
\newtheorem{Lem}[Thm]{Lemma}
\newtheorem{Pro}[Thm]{Proposition}
\newtheorem{Cor}[Thm]{Corollary}

\theoremstyle{definition}

\newtheorem{Que}[Thm]{Question}

\theoremstyle{remark}
\newtheorem{Rem}[Thm]{Remark}
\newtheorem{Def}[Thm]{Definition}

\newcommand{\R}{\mathbf{R}}
\newcommand{\Z}{\mathbf{Z}}

\newcommand{\Q}{\mathbf{Q}}
\newcommand{\C}{\mathbf{C}}
\newcommand{\HH}{\mathbf{H}}
\newcommand{\Hy}{\mathbb{H}}
\newcommand{\Py}{\mathbb{P}}
\newcommand{\cA}{\mathcal{A}}
\newcommand{\cB}{\mathcal{B}}
\newcommand{\cD}{\mathcal{D}}
\newcommand{\cK}{\mathcal{K}}
\newcommand{\cQ}{\mathcal{Q}}
\newcommand{\cS}{\mathcal{S}}
\newcommand{\cU}{\mathcal{U}}

\newcommand{\al}{\alpha}

\newcommand{\ga}{\gamma}

\newcommand{\de}{\delta}
\newcommand{\De}{\Delta}
\newcommand{\ep}{\varepsilon}

\newcommand{\si}{\sigma}

\newcommand{\kap}{\kappa}
\newcommand{\la}{\lambda}
\newcommand{\La}{\Lambda}
\renewcommand{\phi}{\varphi}
\renewcommand{\th}{\theta}

\newcommand{\op}{\operatorname}

\newcommand{\Ric}{\operatorname{Ric}}
\newcommand{\Scal}{\operatorname{Scal}}
\newcommand{\Span}{\operatorname{span}}
\newcommand{\SO}{\operatorname{SO}}
\newcommand{\Sp}{\operatorname{Sp}}
\newcommand{\Stab}{\operatorname{Stab}}
\newcommand{\tr}{\operatorname{tr}}

\newcommand{\id}{\operatorname{id}}

\newcommand{\abs}[1]{\left\lvert #1 \right\rvert }
\newcommand{\norm}[1]{\left\| #1 \right\| }

\newcommand{\sub}{\subset}

\newcommand{\wt}{\widetilde}
\newcommand{\wh}{\widehat}
\newcommand{\set}[1]{\left\{ #1 \right\} }

\begin{document}
\title[Ledger defects and harmonic obstructions]{Ledger defects, harmonic obstructions
for 2-Stein models, and horospherical rigidity}
\author{Chris Connell
and Hemangi Madhusudan Shah
}
\address{Indiana University, Bloomington, US\\
https://orcid.org/0000-0001-8698-9646}
\email{connell@iu.edu}
\address{Harish-Chandra Research Institute, HBNI, Chhatnag Road, Jhusi, Prayagraj 211019, India\\
https://orcid.org/0000-0002-2665-5094}
\email{hemangimshah@hri.res.in}

\begin{abstract}
\noindent
We prove that on a K\"ahler or quaternionic K\"ahler harmonic manifold the third Ledger
defect is an exact sum of two nonnegative terms, so that equality at a single tangent
vector at a single point already forces local symmetry. We then construct a one parameter
family of negatively curved $6$-dimensional $2$-Stein algebraic curvature tensors through
the curvature tensor of $\C \Hy^3$. The nontrivial members are not Osserman, they admit
explicit first jet completions of the differentiated $2$-Stein equations, and yet none of
them occurs at even one point of a harmonic manifold. The last obstruction is a pointwise
test which we formulate for arbitrary algebraic $2$-Stein tensors, and it excludes a
relatively open set of such tensors. Finally we prove sharp horospherical comparison
rigidity for asymptotically harmonic K\"ahler and quaternionic K\"ahler manifolds, together
with a quantitative shape operator estimate and, in the quaternionic case, an inequality
between the Busemann Laplacian and the scalar curvature.
\end{abstract}
\maketitle

\section{Introduction}

Let $(M^n,g)$ be a complete Riemannian manifold. Then it is called (globally)
{\it harmonic}, if the volume density function of a geodesic sphere in polar coordinates is
a radial function. That is, the density in a normal neighbourhood of $p \in M$, expressed
in polar coordinates and given by
$\Theta_p(q) = {r_p}^{n-1}(q)\sqrt{\det(g_{ij})}(q)$, is a radial function for all
$p \in M$. For example, ${\R}^n$ and rank one symmetric spaces are harmonic manifolds.
More details about the theory of harmonic manifolds can be found in \cite{B.78}, and some
important results on the subject can be found in \cite{K.12}, \cite{RS.03}.

The central problem in the subject is the Lichnerowicz conjecture: any simply connected
harmonic manifold is either flat or a rank one symmetric space. The conjecture is proved in
dimensions $\leq 5$, it is open in dimension $6$, and there are counterexamples in all
dimensions $\geq 7$, namely the Damek-Ricci spaces \cite{DR.92}. These nonsymmetric
homogeneous examples are however not K\"ahler; see Theorem A and the ensuing commentary on
p.96 of \cite{BTV.95}.

Every harmonic manifold is $2$-Stein. That is, writing $R_X$ for the Jacobi operator
associated to a tangent vector $X$, there are constants $\rho$ and $H$ with
\[
\tr R_X = \rho \norm{X}^2, \qquad \tr {R_X}^2 = H \norm{X}^4.
\]
The first of these says that $M$ is Einstein. The next Ledger equation is of a different
nature, since besides the third Jacobi moment $\tr {R_X}^3$ it also involves the covariant
derivative of the curvature tensor. It is this asymmetry between the second and the third
Ledger equations that the present paper is about, from three different directions.

Watanabe obtained scalar identities and inequalities for harmonic K\"ahler and harmonic
quaternionic K\"ahler manifolds in \cite{W.75} and \cite{W.76}. Our starting point is the
observation that if one does not eliminate the directional term of the third Ledger
equation, then the same computation yields more than a scalar inequality: a sharp model
expression subtracted from $\tr {R_X}^3$ is exactly a sum of two squares, one of which is
$\norm{\nabla R}^2$. The rigidity that comes out of this is therefore pointwise and
directional, and it does not require equality along all of $T^1M$. This is carried out in
\cref{sec:Kdefect} for the K\"ahler case and in \cref{sec:Qdefect} for the quaternionic
K\"ahler case.

The second theme is the gap between the second and third Jacobi moments in dimension $6$.
In \cref{sec:family} we exhibit a smooth family $A^\th$, with $s = \sin\th$ and $\abs{s}<1$,
of strictly negatively curved algebraic curvature tensors on $\R^6$ satisfying
\[
\tr A^\th_X = -8 \norm{X}^2, \qquad \tr {(A^\th_X)}^2 = 20 \norm{X}^4
\]
for every $X$. Here $A^0$ is the curvature tensor of $\C\Hy^3$ with holomorphic sectional
curvature $-4$, while $A^\th$ fails to be Osserman as soon as $s \neq 0$. Indeed, if we fix
the splitting $\R^6 = \R^2 \oplus \R^4$ used in the construction and put
$a = x_1^2+x_6^2$, $b = x_2^2+x_3^2+x_4^2+x_5^2$, then
\[
\tr {(A^\th_X)}^3 = -68 \norm{X}^6 + 81 s^2 a b^2.
\]
So the deformation is invisible to the first two Ledger equations and is seen precisely at
the third. We also compute the exact range of the sectional curvature of $A^\th$ and show
that the nontrivial members are not K\"ahler with respect to any orthogonal complex
structure.

The restricted first jet problem for this family has an answer which we did not expect.
For every parameter there is a $B^\th \in \cA_1(\R^6)$ satisfying both Bianchi identities,
the differentiated $2$-Stein equations, and
\[
32 \tr {(A^\th_X)}^3 - 9 \tr {(B^\th_X)}^2 = -2176 \norm{X}^6 .
\]
Thus the directional third Ledger defect can be cancelled exactly, for every parameter. For
$s \neq 0$ the jet so obtained is nevertheless not harmonic: a direct contraction gives
$\abs{B^\th}^2 = 4608 s^2$, whereas the Lichnerowicz identity would force $1728 s^2$.
Combining Lichnerowicz with the contracted third Ledger equation we show more, namely that
for $s \neq 0$ the tensor $A^\th$ cannot be the curvature tensor at even one point of a
harmonic $6$-manifold. No completeness is needed anywhere. We state the argument in
\cref{sec:ledger} as a pointwise test that can be applied to an arbitrary algebraic
$2$-Stein tensor, and since the test is strict on our family it also excludes a relatively
open set of algebraic $2$-Stein tensors around each $A^\th$. This is the content of
\cref{sec:firstjet}.

The third theme, taken up in \cref{sec:AH-comparison}, is the horospherical notion of
asymptotic harmonicity. Under sharp lower curvature bounds, Hessian comparison for the
distance function passes to Busemann functions, and one obtains model rigidity at equality
for asymptotically harmonic K\"ahler and quaternionic K\"ahler manifolds without assuming a
compact quotient. The same computation controls the horospherical shape operator
quantitatively in terms of the deficit of the mean curvature, and in the quaternionic
K\"ahler case it also yields an inequality between the common Busemann Laplacian and the
scalar curvature alone. Some realization and prolongation problems left open by our
construction are collected in \cref{sec:further-directions}, and the exact computational
certificates used for the $6$-dimensional family are described in the appendix.

\subsection*{Acknowledgements.}
The first author gratefully acknowledges partial support from the Simons Foundation (grant \#965245) and the National Science Foundation (grant DMS-2514510). The second author is grateful to the Department of Mathematics at Indiana University Bloomington
for its warm hospitality and generous support during the visit in which this work was initiated.

\paragraph{\bf Use of artificial intelligence.}
OpenAI's ChatGPT-5 was used for editorial assistance, generation of code for symbolic verification, and in the proof of the main Theorems of \cref{sec:AH-comparison} as a result of exploratory ideas on Busemann rigidity. The authors independently verified all arguments and computations and take full responsibility for the content.

\section{Ledger equations and curvature conventions}
\label{sec:ledger}

The Riemannian curvature tensor $R$ of $M$ is defined by
\[
R(X,Y)Z = \nabla_{[X,Y]}Z - \nabla_X \nabla_Y Z + \nabla_Y \nabla_X Z,
\]
and we take $\De = \tr \nabla^2$. Relative to a local orthonormal frame $(e_i)$ we write
$R_{ijkl} = \langle R(e_i,e_j)e_k, e_l\rangle$, so that
\[
R_{ijkl} = -R_{jikl} = -R_{ijlk} = R_{klij}, \qquad R_{ijkl}+R_{jkil}+R_{kijl} = 0,
\]
and
\[
\Ric(Y,Z) = \sum_i R(Y,e_i,Z,e_i), \qquad \abs{R}^2 = \sum_{i,j,k,l} R_{ijkl}^2 .
\]
The same full component convention is used for $\norm{\nabla R}^2$. For $X\in T_pM$ the
\emph{Jacobi operator} $R_X$ and its derivative $R'_X$ are the linear transformations of
$T_pM$ given by
\begin{eqnarray}\label{lt}
R_X(Y) = R(X,Y)X, \qquad R'_X(Y) = (\nabla_X R)(X,Y)X .
\end{eqnarray}
With these conventions $\langle R_X Y, Y\rangle$ is the sectional curvature of the plane
spanned by orthonormal $X$ and $Y$, and the curvature symmetries together with their
covariant derivatives show that $R_X$ and $R'_X$ are self adjoint and kill $X$.

A $(0,4)$-tensor on a Euclidean vector space is an {\em algebraic curvature tensor} if it
has the two skew symmetries, the pair interchange symmetry, and the first Bianchi identity
listed above for $R$. For such a tensor $A$ on $(V,\langle\cdot,\cdot\rangle)$ and
$X \in V$ we again put
\[
A_X : V \to V, \qquad \langle A_X(Y),Z\rangle = A(X,Y,X,Z),
\]
which is the same as $A_X(Y) = A(X,Y)X$ once $A$ is identified with its curvature operator
form by $\langle A(X,Y)Z,W\rangle = A(X,Y,Z,W)$. Since $A_XX = 0$, the subspace $X^\perp$
is $A_X$ invariant.

\begin{Def}
An algebraic curvature tensor $A$ is {\em Osserman} if the eigenvalues of
$A_X|_{X^\perp}$, counted with multiplicity, do not depend on the choice of unit vector
$X \in V$; equivalently, if the characteristic polynomial
$\det(\la I - A_X|_{X^\perp})$ is independent of $X$ in the unit sphere of $V$, or again if
the spectrum of $\norm{X}^{-2} A_X|_{X^\perp}$ is independent of the nonzero vector $X$.
\end{Def}

\begin{Def}
An algebraic curvature tensor $A$ is {\em $k$-Stein} if there are constants
$c_1,\dots,c_k$ with
\[
\tr {A_X}^j = c_j \norm{X}^{2j} \qquad (j = 1,\dots,k;\ X \in V).
\]
We write $c_1 = \rho$ and $c_2 = H$ throughout for the two $2$-Stein constants.
\end{Def}

We shall need the elementary fact that an algebraic curvature tensor is determined by its
Jacobi operators.

\begin{Lem}\label{lem:Jacobi-determines-R}
Let $A$ and $\wt{A}$ be algebraic curvature tensors on a real inner product space. If
$A_X = \wt{A}_X$ for every $X$, then $A = \wt{A}$.
\end{Lem}

\begin{proof}
Put $D = A - \wt{A}$ and use its curvature operator form. Polarizing $D_XY = 0$ in $X$
gives
\[
D(X,Y)Z + D(Z,Y)X = 0,
\]
and hence $D(X,Y)Z = D(Y,Z)X$. Polarizing $D_YX = 0$ in $Y$ and using the skew symmetry in
the first two entries gives $D(Z,X)Y = D(X,Y)Z$. Now the first Bianchi identity yields
\[
0 = D(X,Y)Z + D(Y,Z)X + D(Z,X)Y = 3 D(X,Y)Z,
\]
so that $D = 0$.
\end{proof}

Since the first Ledger equation says that $M$ is Einstein, we may write $\Ric = \rho g$ and
$\tau = n \rho$ for the scalar curvature. As in the introduction, let $f$ be the
characteristic function, defined by $\De(\frac12 s_p^2) = f(\frac12 s_p^2)$, where $s_p$ is
the distance from $p$. It can be shown that for a harmonic manifold
$\dot f(0), \ddot f(0), \dddot f(0)$ are all constants; for details see \cite{W.75}. For a
unit vector $X$ the first three Ledger equations then read
\begin{align}
\tr R_X &= \rho, \label{eq:ledger1}\\
\tr {R_X}^2 &= -\frac{45}{8}\ddot f(0) = H, \label{eq:ledger2}\\
32 \tr {R_X}^3 - 9 \tr {R'_X}^2 &= -315\, \dddot f(0). \label{3s}
\end{align}
The Ledger equations take on a few different forms in the literature. For the formulation
\eqref{3s} see Proposition 6.46 of \cite{B.78}, or equation $H3'$ on p.259 of \cite{EPS.22}
where the constant on the right is computed in terms of $\dddot f(0)$ in their equation
(6.1). We shall also use the relation
\begin{eqnarray}\label{normR}
\abs{R}^2 = -\frac{2n}{3}\rho^2 + \frac{2n(n+2)}{3} H,
\end{eqnarray}
which is Proposition 6.57 of \cite{B.78} rewritten by means of \eqref{eq:ledger2}. In
particular $\abs{R}^2$ is constant on a harmonic manifold.

For reference we define the two cubic contractions
\begin{align*}
\wh R &= R_{abcd}R_{abuv}R_{cduv}, \\
\mathring R &= R_{abcd}R_{aucv}R_{budv},
\end{align*}
where the repeated indices are summed with respect to a local orthonormal frame. Since $M$
is Einstein and $\abs{R}^2$ is constant by \eqref{normR}, the Lichnerowicz identity
(see (5.7) of \cite{EPS.17}, translated to our curvature convention) gives
\begin{eqnarray}\label{e11}
\norm{\nabla R}^2 + 2 \rho \abs{R}^2 - \wh R - 4 \mathring R = 0,
\end{eqnarray}
and the contracted third Ledger equation of Watanabe (Proposition 3.3 of \cite{W.75}) is
\begin{eqnarray}\label{e21}
27 \norm{\nabla R}^2 - 32 \left(n \rho^3 + \frac92 \rho \abs{R}^2 + \frac72 \wh R
- \mathring R\right) = 315\, n (n+2)(n+4)\, \dddot f(0).
\end{eqnarray}
Note that \eqref{e11} differs slightly from (6.65) of \cite{B.78}, which turned out to be
incorrect; see (5.7) of \cite{EPS.17}. The signs in \eqref{3s}--\eqref{e21} are those of
the curvature and component conventions fixed above. Watanabe uses the opposite convention,
so his cubic contractions have to be converted before his formulas are used here. As a
diagnostic, on $\C\Hy^3$ with holomorphic sectional curvature $-4$ our conventions give
\begin{eqnarray}\label{eq:CH3-diagnostic}
\rho = -8, \qquad \abs{R}^2 = 384, \qquad \wh R = -4608, \qquad \mathring R = -384 .
\end{eqnarray}
For six dimensional versions of these identities compare (5.7) and (5.13) of \cite{EPS.17},
where the signs must likewise be translated.

The following theorem is nothing but a bookkeeping of \eqref{3s}, \eqref{e11} and
\eqref{e21}, but it is convenient to have it stated once and for all for an arbitrary
algebraic $2$-Stein tensor. It is what we use in \cref{sec:firstjet} to rule out our
$6$-dimensional models, and it requires neither completeness nor any global hypothesis.

\begin{Thm}\label{thm:algebraic-harmonic-obstruction}
Let $A$ be an algebraic $2$-Stein curvature tensor on an $n$-dimensional Euclidean vector
space, with $\tr A_X = \rho \norm{X}^2$. Using the full component norm and the two cubic
contractions defined above, with $A$ in place of $R$, set
\begin{align}
N_A &= \wh A + 4\mathring A - 2\rho \abs{A}^2, \label{eq:algebraic-NA}\\
C_A &= n\rho^3 + \frac92 \rho \abs{A}^2 + \frac72 \wh A - \mathring A,
\label{eq:algebraic-CA}\\
F_A &= \frac{27 N_A - 32 C_A}{n(n+2)(n+4)} . \label{eq:algebraic-FA}
\end{align}
Suppose that, after an orthogonal identification $T_pM \cong V$, we have $R_p = A$ at a
point $p$ of a harmonic $n$-manifold $M$. Then
\begin{eqnarray}\label{eq:algebraic-realization-scalars}
\norm{\nabla R}_p^2 = N_A, \qquad 315\, \dddot f(0) = F_A,
\end{eqnarray}
and for every $X \in V$,
\begin{eqnarray}\label{eq:algebraic-realization-directional}
9 \tr {(R'_X)}^2 = 32 \tr {A_X}^3 + F_A \norm{X}^6 .
\end{eqnarray}
Consequently, if $A$ is realizable at a point of a harmonic manifold then
\begin{eqnarray}\label{eq:algebraic-realization-inequalities}
N_A \geq 0, \qquad 32 \tr {A_X}^3 + F_A \norm{X}^6 \geq 0 \quad \text{for all } X \in V.
\end{eqnarray}
Failure of either inequality rules out such a realization at even one point.
\end{Thm}

\begin{proof}
Assume $R_p = A$. Evaluating \eqref{e11} at $p$ gives
\[
\norm{\nabla R}_p^2 = \wh A + 4 \mathring A - 2\rho \abs{A}^2 = N_A,
\]
and substituting this in \eqref{e21} gives
$27 N_A - 32 C_A = 315\, n(n+2)(n+4) \dddot f(0)$, that is, $315 \dddot f(0) = F_A$. For a
unit vector $X$ the directional equation \eqref{3s} then becomes
\[
9\tr {(R'_X)}^2 = 32 \tr {A_X}^3 + F_A .
\]
Both sides are homogeneous of degree six in $X$, which gives
\eqref{eq:algebraic-realization-directional} for arbitrary $X$. Finally
$N_A = \norm{\nabla R}_p^2 \geq 0$, and $R'_X$ is self adjoint, so that
$\tr {(R'_X)}^2 = \norm{R'_X}^2 \geq 0$. This is
\eqref{eq:algebraic-realization-inequalities}.
\end{proof}

\section{K\"ahler harmonic manifolds}
\label{sec:Kdefect}

All dimensions in this section are real. By a K\"ahler manifold $(M^{2m},g,J)$ we mean as
usual that $J^2 = -\id$, that $J$ is orthogonal, and that $\nabla J = 0$; in particular $J$
is an integrable complex structure. We denote by $\wt{M}$ the universal cover of $M$.

For a unit tangent vector $X$ on a K\"ahler harmonic $n$-manifold put
\begin{eqnarray}\label{eq:Kdef}
\cD_{\rm K}(X) = \tr {R_X}^3 - \frac{\rho}{3(n+2)(n+4)}
\left((13n + 56)\tr {R_X}^2 - 10\rho^2\right).
\end{eqnarray}

\begin{Thm}\label{thm:Kdefect}
Let $(M^{2m},g,J)$ be a connected K\"ahler harmonic manifold and put $n = 2m$. Then for
every $X \in T^1M$,
\begin{eqnarray}\label{eq:Kexact}
32 n (n+2)(n+4)\, \cD_{\rm K}(X) = 5 \norm{\nabla R}^2 + 9 n(n+2)(n+4) \tr {R'_X}^2 .
\end{eqnarray}
In particular $\cD_{\rm K}(X) \geq 0$, and equality for one $X \in T^1M$ at one point holds
if and only if $M$ is locally symmetric. If $M$ is complete this is the same as saying that
$\wt{M}$ is isometric to one of $\C^m$, $\Py^m_\C$ or $\Hy^m_\C$ after scaling.
\end{Thm}

\begin{proof}
In any K\"ahler harmonic manifold we have, by Proposition 4.1 of \cite{W.75},
\begin{eqnarray}\label{e31}
4\mathring R - 2 \wh R = 45\, \tau \ddot f(0).
\end{eqnarray}
Eliminate $\mathring R$ and $\wh R$ from \eqref{e11}, \eqref{e21} and \eqref{e31}, and then
substitute $\dddot f(0)$ from \eqref{3s}. Using \eqref{normR} and \eqref{eq:ledger2} to
express $\abs{R}^2$ and $\ddot f(0)$ in terms of $\rho$ and $\tr {R_X}^2$, this leaves
\begin{align*}
5\norm{\nabla R}^2 &+ 9n(n+2)(n+4)\tr {R'_X}^2 \\
&= 32 n(n+2)(n+4) \tr {R_X}^3 + \frac{320n}{3}\rho^3
- \frac{32n}{3}(13n+56)\, \rho \tr {R_X}^2,
\end{align*}
which is precisely \eqref{eq:Kexact}.

Both terms on the right hand side of \eqref{eq:Kexact} are nonnegative, whence
$\cD_{\rm K} \geq 0$. If equality holds for some $X \in T^1_pM$, then
$\norm{\nabla R}_p = 0$. By Theorem 5.3 of \cite{W.75}, $\norm{\nabla R}$ is constant on a
connected K\"ahler harmonic manifold, and therefore $\nabla R \equiv 0$ and $M$ is locally
symmetric. Conversely local symmetry gives $\nabla R = 0$ and $R'_X = 0$, so that
\eqref{eq:Kexact} is an equality in every direction.

Suppose finally that $M$ is complete. Then $\wt M$ is a complete simply connected harmonic
symmetric space, hence flat or rank one symmetric, and the K\"ahler condition leaves
exactly $\C^m$, $\Py^m_\C$ and $\Hy^m_\C$ up to scaling.
\end{proof}

\begin{Rem}
Note that when $M = \Hy_\C^m$ we can normalize the metric so that the holomorphic sectional
curvature is $-4$. Then it follows that $\Theta(r) = \sinh^{2m-1}(r)\cosh r$; cf. Theorem 2
of \cite{RR.97}.
\end{Rem}

\begin{Rem}
If the manifold in \cref{thm:Kdefect} is not locally symmetric, then $\norm{\nabla R} > 0$
is constant, and hence
\[
\cD_{\rm K}(X) \geq \frac{5\norm{\nabla R}^2}{32n(n+2)(n+4)} > 0
\]
uniformly for $X \in T^1M$.
\end{Rem}

The second Ledger equation alone already carries some rigidity, which we record next
because it is what makes the corollary after it immediate.

\begin{Pro}\label{prop:K-second-moment}
Let $(M^n,g,J)$ be connected, harmonic and K\"ahler, and let $\cB$ denote its Bochner
curvature tensor, the totally trace-free component of its K\"ahler curvature tensor. Then
\begin{eqnarray}\label{eq:K-Bochner-norm}
\abs{\cB}^2 = \frac{2n(n+2)}{3}\left(H - \frac{(n+14)}{(n+2)^2}\rho^2\right).
\end{eqnarray}
Consequently, if for one $X \in T^1M$ we have
\begin{eqnarray}\label{eq:K-two-moment-rigidity}
(n+2)^2 \tr {R_X}^2 = (n+14)(\tr R_X)^2,
\end{eqnarray}
then $M$ has constant holomorphic sectional curvature.
\end{Pro}

\begin{proof}
Put $c = \rho/(n+2)$ and let $R_{\rm sf}$ be the complex space form tensor determined by
$g$ and $J$ with holomorphic sectional curvature $4c$. It has Einstein constant $\rho$.
Since $R$ is Einstein, its orthogonal K\"ahler curvature decomposition is
$R = R_{\rm sf} + \cB$.\footnote{See R.~L.~Bryant, \emph{Bochner--K\"ahler metrics},
J.~Amer.\ Math.\ Soc.\ \textbf{14} (2001), 623--715, the subsection on curvature decomposition.}
The Jacobi eigenvalues of $R_{\rm sf}$ on $X^\perp$ for a unit $X$ are $4c$ once and $c$
with multiplicity $n-2$. Its second moment is therefore $(n+14)c^2$, and \eqref{normR} gives
\[
\abs{R_{\rm sf}}^2 = \frac{8n}{n+2}\rho^2,
\]
so subtracting this squared norm from $\abs{R}^2$ in \eqref{normR} gives
\eqref{eq:K-Bochner-norm}.

On a harmonic manifold $\tr R_X = \rho$ and
$\tr {R_X}^2 = H$ for every unit $X$, so \eqref{eq:K-two-moment-rigidity} makes the right
hand side of \eqref{eq:K-Bochner-norm} vanish. Hence $\cB = 0$, which is exactly the
complex space form condition.
\end{proof}

\begin{Cor}\label{cor:Kspectrum}
Let $M$ be as in \cref{thm:Kdefect} and suppose that for one $X \in T^1M$ the spectrum of
$R_X|_{X^\perp}$ is $\set{4c,c,\dots,c}$ for some $c \in \R$. Then $M$ is locally
symmetric, and if $M$ is complete then $\wt M$ is the complex space form of holomorphic
sectional curvature $4c$.
\end{Cor}

\begin{proof}
The displayed spectrum gives
\[
\rho = (n+2)c, \qquad \tr {R_X}^2 = (n+14)c^2, \qquad \tr {R_X}^3 = (n+62)c^3 .
\]
The first two of these already satisfy \eqref{eq:K-two-moment-rigidity}, so
\cref{prop:K-second-moment} applies. Alternatively, substituting all three moments in
\eqref{eq:Kdef} gives $\cD_{\rm K}(X) = 0$, and \cref{thm:Kdefect} applies.
\end{proof}

\begin{Rem}
Writing $\rho = \sum_i \la_i$ for the sectional curvatures $\la_i$ of $R_X$, the
$(\frac13,\frac23)$-H\"older inequality gives
\[
\abs{\sum_i \la_i} \leq \left(\sum_i \abs{\la_i}^3\right)^{\frac13}
\left(\sum_i 1\right)^{\frac23},
\]
and hence we always have
\[
\tr \abs{R_X}^3 \geq \frac{1}{(n-1)^2}\abs{\rho}^3 .
\]
Equality at each $X$ implies that all the sectional curvatures are pointwise constant,
which by Schur's lemma makes them globally constant. The only K\"ahler manifolds of
constant sectional curvature are those covered by $\C^m$.
\end{Rem}

\begin{Rem}
For a K\"ahler harmonic manifold, Theorem 5.3 of \cite{W.75} shows that
$\norm{\nabla R}, \mathring R, \wh R$ are all constants. This can also be seen directly
from the equations above. Eliminating $\wh R$ and $\mathring R$ between \eqref{e11},
\eqref{e21} and \eqref{e31} expresses $\norm{\nabla R}^2$ in terms of $\rho$, $\abs{R}^2$,
$\ddot f(0)$ and $\dddot f(0)$, all of which are constants; then \eqref{e11} makes $\wh R$
constant, and finally \eqref{e31} makes $\mathring R$ constant.
\end{Rem}

\section{Quaternionic K\"ahler harmonic manifolds}
\label{sec:Qdefect}

By quaternionic K\"ahler in real dimension $n = 4m \geq 8$ we mean that the rank three
subbundle $\cQ \sub \op{End}(TM)$, locally spanned by orthogonal almost complex structures
$I,J,K$ satisfying the quaternion relations, is parallel; equivalently
$\op{Hol}^0(g) \sub \Sp(m)\Sp(1)$. We allow the scalar flat, that is hyperk\"ahler, case.
The restriction on the dimension avoids the exceptional four dimensional terminology.

For $X \in T^1M$ put
\begin{align}\label{eq:Qdef}
\begin{split}
\cD_{\rm Q}(X) = \tr {R_X}^3 - \frac{\rho}{3(n+8)^3(n+4)}\big(&(13n+284)(n+8)^2\tr {R_X}^2\\
&- 10 (n(n+28)+1024)\rho^2\big).
\end{split}
\end{align}

\begin{Thm}\label{thm:Qdefect}
Let $(M^n,g,\cQ)$ be a connected quaternionic K\"ahler harmonic manifold with
$n = 4m \geq 8$. Then for every $X \in T^1M$,
\begin{eqnarray}\label{eq:Qexact}
32n(n+2)(n+4)\, \cD_{\rm Q}(X) = 5\norm{\nabla R}^2 + 9n(n+2)(n+4)\tr {R'_X}^2 .
\end{eqnarray}
Thus $\cD_{\rm Q}(X) \geq 0$, and equality for one $X \in T^1M$ at one point holds if and
only if $M$ is locally symmetric. If $M$ is complete, local symmetry is equivalent to
$\wt M$ being isometric, up to scaling, to one of $\HH^m$, $\Py^m_\HH$ or $\Hy^m_\HH$.
\end{Thm}

\begin{proof}
In any quaternionic K\"ahler harmonic manifold we have, by Proposition 4.1 of \cite{W.76},
\begin{eqnarray}\label{e3}
4\mathring R - 2\wh R + A_n \tau \abs{R}^2 + B_n \tau^3 = C_n \tau \ddot f(0),
\end{eqnarray}
where
\[
A_n = \frac{60}{n(n+8)}, \qquad B_n = \frac{24(n^2-72n-64)}{n^2(n+8)^3},
\qquad C_n = \frac{45(n+2)}{n+8}.
\]
Eliminating the two cubic contractions from \eqref{e11}, \eqref{e21} and \eqref{e3}, and
then using \eqref{3s} together with \eqref{normR}, gives
\begin{align*}
5\norm{\nabla R}^2 &+ 9n(n+2)(n+4)\tr {R'_X}^2 \\
&= 32n(n+2)(n+4)\tr {R_X}^3
+ \frac{320n(n+2)(n(n+28)+1024)}{3(n+8)^3}\rho^3 \\
&\qquad - \frac{32n(n+2)(13n+284)}{3(n+8)}\rho \tr {R_X}^2,
\end{align*}
which is \eqref{eq:Qexact}.

If instead we stop before using the directional equation \eqref{3s}, the same elimination
gives
\begin{align*}
5\norm{\nabla R}^2 = {}& -315\, n(n+2)(n+4)\dddot f(0)
+ \frac{320n(n+2)(n(n+28)+1024)}{3(n+8)^3}\rho^3 \\
&- \frac{32n(n+2)(13n+284)}{3(n+8)}\rho H .
\end{align*}
Everything on the right is constant on a connected harmonic manifold, so
$\norm{\nabla R}^2$ is constant. Hence equality in \eqref{eq:Qexact} in one direction at
one point gives $\norm{\nabla R}_p = 0$ and so $\nabla R \equiv 0$. The converse and the
complete case are as in \cref{thm:Kdefect}, the quaternionic K\"ahler holonomy condition in
real dimension at least eight leaving exactly $\HH^m$, $\Py^m_\HH$ and $\Hy^m_\HH$ up to
scaling.
\end{proof}

\begin{Pro}\label{prop:Q-second-moment}
Let $(M^n,g,\cQ)$ be connected, harmonic and quaternionic K\"ahler with $n \geq 8$, and let
$W^\cQ$ denote its quaternionic Weyl tensor. Then
\begin{eqnarray}\label{eq:Q-Weyl-norm}
\abs{W^\cQ}^2 = \frac{2n(n+2)}{3}\left(H - \frac{(n+44)}{(n+8)^2}\rho^2\right).
\end{eqnarray}
Consequently, if for one $X \in T^1M$ we have
\begin{eqnarray}\label{eq:Q-two-moment-rigidity}
(n+8)^2 \tr {R_X}^2 = (n+44)(\tr R_X)^2,
\end{eqnarray}
then $M$ has constant quaternionic sectional curvature.
\end{Pro}

\begin{proof}
The scalar quaternionic space form component has squared norm
\[
\abs{R_{\rm sf}}^2 = \frac{4n(5n+4)}{(n+8)^2}\rho^2,
\]
and is orthogonal to $W^\cQ$. Subtracting it from \eqref{normR} gives
\eqref{eq:Q-Weyl-norm}. The moment condition \eqref{eq:Q-two-moment-rigidity} makes the
right hand side vanish, so $W^\cQ = 0$ and the curvature tensor is that of a quaternionic
space form.
\end{proof}

\begin{Cor}
Let $M$ be as in \cref{thm:Qdefect} and suppose that for one $X \in T^1M$ the spectrum of
$R_X|_{X^\perp}$ is $\set{4c,4c,4c,c,\dots,c}$ for some $c \in \R$. Then $M$ is locally
symmetric, and if $M$ is complete then $\wt M$ is the quaternionic space form of
quaternionic sectional curvature $4c$.
\end{Cor}

\begin{proof}
Here
\[
\rho = (n+8)c, \qquad \tr {R_X}^2 = (n+44)c^2, \qquad \tr {R_X}^3 = (n+188)c^3,
\]
so that the first two moments satisfy \eqref{eq:Q-two-moment-rigidity} and
\cref{prop:Q-second-moment} applies. Alternatively all three moments make \eqref{eq:Qdef}
vanish and \cref{thm:Qdefect} applies.
\end{proof}

\begin{Rem}
The restriction $n \geq 8$ is essential for the equality classification. In real dimension
four the phrase quaternionic K\"ahler is convention dependent, and additional rank one
symmetric models such as $\Py^2_\C$ with the appropriate orientation enter.
\end{Rem}

\begin{Rem}
It was shown in Theorem A and the ensuing remark on p.96 of \cite{BTV.95} that nonsymmetric
Damek-Ricci spaces do not admit K\"ahler or quaternionic K\"ahler structures. The following
two results of Ramachandran and Ranjan \cite{RR.97} and of Itoh et al. \cite{IKPS.16} are
evocative in the present context. If $(M,g,J)$ (resp. $(M,g,\cQ)$) is a noncompact simply
connected K\"ahler (resp. quaternionic K\"ahler) harmonic manifold with volume density
$\Theta_p(r) = \sinh^{2m-1}r\, \cosh r$ (resp. $\Theta_p(r) = \sinh^{4m-1}r\, \cosh^3 r$),
then $M$ is isometric to the complex (resp. quaternionic) hyperbolic space. And if
$(M,g,J)$ (resp. $(M,g,\cQ)$) is a nonpositively curved harmonic K\"ahler (resp.
quaternionic K\"ahler) manifold of dimension $2m \geq 4$ (resp. $4m \geq 8$) with volume
entropy $h(M,g) = 2m$ (resp. $4m+2$) and $\rho = -2(m+1)$ (resp. $-4(m+2)$), then $M$ is
isometric to $\Hy^m_\C$ (resp. $\Hy^m_\HH$). \cref{thm:Kdefect} and \cref{thm:Qdefect}
generalize both of these in the nonpositively curved setting.
\end{Rem}

\section{A negatively curved 2-Stein deformation of $\C\Hy^3$}
\label{sec:family}

In dimension $5$ Nikolayevsky \cite{N.05} showed that the first two Ledger equations
already force a harmonic manifold to be symmetric. We now turn to dimension $6$ and
construct algebraic curvature tensors which satisfy the first two Ledger equations, sit
arbitrarily close to the curvature tensor of $\C\Hy^3$, are strictly negatively curved, and
are not Osserman. In \cref{sec:firstjet} we show that none of them can occur at a point of
a harmonic manifold, so that the third Ledger equation is doing genuine work here.

Let $V = \R^6$ with the standard orthonormal basis $e_1,\dots,e_6$. For
$\th \in (-\pi/2,\pi/2)$ put $s = \sin \th$ and $c = \cos\th$. We define a four tensor
$A^\th$ by listing its nonzero components, extending the displayed assignments by skew
symmetry in each pair and by pair interchange, and setting to zero every component not so
determined. The first Bianchi identity is verified below. Writing
$\kap_{ij} = A^\th_{ijij}$, the sectional components are
\begin{align*}
&\kap_{12}=\kap_{13}=\kap_{14}=\kap_{15}=-1, \qquad \kap_{16}=-4,\\
&\kap_{23}=\kap_{24}=\kap_{26}=-1, \qquad \kap_{25}=-4,\\
&\kap_{35}=\kap_{36}=\kap_{45}=\kap_{46}=\kap_{56}=-1, \qquad \kap_{34}=-4,
\end{align*}
and the remaining prescribed components are
\begin{align*}
&A^\th_{1326}=-s, &&A^\th_{1436}=c, &&A^\th_{1456}=s, &&A^\th_{1526}=c,\\
&A^\th_{1546}=-s, &&A^\th_{1236}=s, &&A^\th_{1256}=-c, &&A^\th_{1346}=-c,\\
&A^\th_{2345}=1, &&A^\th_{2435}=-1, &&A^\th_{1623}=-2s, &&A^\th_{1625}=2c,\\
&A^\th_{1634}=2c, &&A^\th_{1645}=-2s, &&A^\th_{2534}=-2. &&
\end{align*}
The last five of these are the components forced by the first Bianchi identity. For
$X = \sum_i x_i e_i$ put
\begin{eqnarray}\label{eq:ab}
r^2 = \norm{X}^2, \qquad a = x_1^2+x_6^2, \qquad b = x_2^2+x_3^2+x_4^2+x_5^2,
\end{eqnarray}
so that $a + b = r^2$.

\begin{Thm}\label{thm:family}
The tensor $A^\th$ is an algebraic curvature tensor, and for every nonzero $X \in \R^6$ the
characteristic polynomial of $A^\th_X|_{X^\perp}$ is
\begin{eqnarray}\label{eq:charpoly}
(\la + r^2)^2\left(\la^3 + 6r^2\la^2 + 9r^4\la + 4r^6 - 27 s^2 a b^2\right).
\end{eqnarray}
Consequently:
\begin{enumerate}
\item $A^\th$ is $2$-Stein, with
\begin{eqnarray}\label{eq:2steinfamily}
\tr A^\th_X = -8r^2, \qquad \tr {(A^\th_X)}^2 = 20 r^4 .
\end{eqnarray}
\item $A^0$ is the curvature tensor of $\C\Hy^3$ with holomorphic sectional curvature $-4$.
\item If $\abs{s} < 1$, then $A^\th$ has strictly negative sectional curvature.
\item The third Jacobi moment is
\begin{eqnarray}\label{eq:thirdfamily}
\tr {(A^\th_X)}^3 = -68 r^6 + 81 s^2 a b^2,
\end{eqnarray}
so that $A^\th$ is not Osserman, and in particular not $3$-Stein, whenever $s \neq 0$.
\item For $\norm{X}=1$,
\begin{eqnarray}\label{eq:maxthird}
\max_{\norm{X}=1}\tr {(A^\th_X)}^3 = -68 + 12 s^2,
\end{eqnarray}
and hence $A^\th$ and $A^{\th'}$ are orthogonally inequivalent whenever
$\abs{\sin\th} \neq \abs{\sin\th'}$.
\end{enumerate}
\end{Thm}

The proof is preceded by an algebraic lemma which reduces everything to two coordinates.
For $i<j$ let $E_{ij} \in \mathfrak{so}(6)$ be given by
\[
E_{ij}e_i = -e_j, \qquad E_{ij}e_j = e_i, \qquad E_{ij}e_k = 0 \quad (k \neq i,j).
\]

\begin{Lem}\label{lem:normalform}
Put $U = \Span\set{e_1,e_6}$ and $W = \Span\set{e_2,e_3,e_4,e_5}$. For every $\th$ the
tensor $A^\th$ is invariant under a subgroup
\[
G \cong \SO(2) \times \Sp(1) \sub \SO(U)\times \SO(W),
\]
and consequently for every $X \in V$ there is a $g \in G$ with
\[
gX = p e_1 + q e_2, \qquad p^2 = x_1^2+x_6^2 = a, \qquad q^2 = x_2^2+x_3^2+x_4^2+x_5^2 = b.
\]
In particular the characteristic polynomial of $A^\th_X$ depends only on $a$ and $b$.
\end{Lem}

\begin{proof}
For the natural infinitesimal action of $\mathfrak{so}(6)$ on algebraic curvature tensors,
direct substitution in the component prescriptions gives
\[
E_{16}\cdot A^\th = 0, \quad (E_{23}-E_{45})\cdot A^\th = 0, \quad
(E_{24}+E_{35})\cdot A^\th = 0, \quad (E_{25}-E_{34})\cdot A^\th = 0.
\]
This verification is coefficientwise in $1$, $s$ and $c$, and so does not use the relation
$s^2+c^2=1$.

The first generator produces the standard $\SO(2)$ action on $U$. Identify $W$ with the
quaternions by $e_2 = 1, e_3 = \mathbf{i}, e_4 = \mathbf{j}, e_5 = \mathbf{k}$. Up to an
overall sign the remaining three generators are right multiplication by
$\mathbf i, \mathbf j, \mathbf k$, and hence generate the standard $\Sp(1)$ action on
$W \cong \HH$.

Since $\SO(2)$ and $\Sp(1)$ act transitively on the unit spheres of $U$ and $W$
respectively, writing $X = X_U + X_W$ we may choose $g \in G$ with
$gX = \norm{X_U}e_1 + \norm{X_W}e_2 = pe_1 + qe_2$. As $g$ preserves $A^\th$, the Jacobi
operators $A^\th_X$ and $A^\th_{gX}$ are orthogonally conjugate.
\end{proof}

\begin{proof}[Proof of \cref{thm:family}]
The pair symmetries are built into the definition. Up to those symmetries the only nonzero
first Bianchi sums are
\begin{align*}
A_{1236}+A_{2316}+A_{3126} &= s - 2s + s = 0,\\
A_{1256}+A_{2516}+A_{5126} &= -c + 2c - c = 0,\\
A_{1346}+A_{3416}+A_{4136} &= -c + 2c - c = 0,\\
A_{1456}+A_{4516}+A_{5146} &= s - 2s + s = 0,\\
A_{2345}+A_{3425}+A_{4235} &= 1 - 2 + 1 = 0,
\end{align*}
every other Bianchi sum either containing a repeated index or consisting entirely of zero
components. So the last five mixed prescriptions are exactly the values forced by the first
ten, and $A^\th$ is an algebraic curvature tensor.

Form now the symmetric $6\times 6$ matrix
$(A^\th_X)_{j\ell} = \sum_{i,k}x_ix_k A^\th_{ijk\ell}$, which annihilates $X$. By
\cref{lem:normalform} it suffices to treat $X = pe_1+qe_2$ with $p^2 = a$, $q^2 = b$ and
$p^2+q^2 = r^2$. In the ordered basis $e_1,\dots,e_6$ direct substitution in the component
prescriptions gives
\[
A^\th_X =
\begin{pmatrix}
-q^2 & pq & 0&0&0&0\\
pq & -p^2 & 0&0&0&0\\
0&0&-r^2&0&0&-3spq\\
0&0&0&-r^2&0&0\\
0&0&0&0&-(p^2+4q^2)&3cpq\\
0&0&-3spq&0&3cpq&-(4p^2+q^2)
\end{pmatrix}.
\]
The upper left $2\times 2$ block has eigenvalues $0$ and $-r^2$, its kernel being spanned
by $X$, and $e_4$ is an eigenvector with eigenvalue $-r^2$. It remains to compute the
characteristic polynomial of the restriction to $\Span\set{e_3,e_5,e_6}$. Put $u = p^2$ and
$v = q^2$, so that $u+v = r^2$. The remaining determinant is
\begin{align*}
D(\la) &= \det \begin{pmatrix}
\la + r^2 & 0 & 3spq\\
0 & \la+u+4v & -3cpq\\
3spq & -3cpq & \la+4u+v
\end{pmatrix}\\
&= (\la+r^2)\left[(\la+u+4v)(\la+4u+v) - 9c^2uv\right] - 9s^2uv(\la+u+4v).
\end{align*}
Using $c^2 = 1-s^2$ we have
$(\la+u+4v)(\la+4u+v) - 9c^2uv = \la^2 + 5r^2\la + 4r^4 + 9s^2uv$, and therefore
\begin{align*}
D(\la) &= (\la+r^2)(\la^2+5r^2\la+4r^4+9s^2uv) - 9s^2uv(\la+u+4v)\\
&= (\la+r^2)^2(\la+4r^2) - 27s^2uv^2\\
&= \la^3+6r^2\la^2+9r^4\la+4r^6-27s^2ab^2 .
\end{align*}
Combining this with the two eigenvalues $-r^2$ gives \eqref{eq:charpoly}.

The sum and the sum of squares of the five roots in \eqref{eq:charpoly} are $-8r^2$ and
$20r^4$, which is \eqref{eq:2steinfamily}. If $s=0$ the polynomial becomes
$(\la+r^2)^4(\la+4r^2)$. To identify the tensor in that case, define the orthogonal complex
structure $J_0$ by
\[
J_0e_1 = e_6, \qquad J_0e_2 = -e_5, \qquad J_0e_3 = -e_4 .
\]
At $s=0$, and hence $c=1$, the displayed components agree with
\begin{align*}
A^0(X,Y,Z,W) = -\big(&\langle X,Z\rangle\langle Y,W\rangle
- \langle X,W\rangle\langle Y,Z\rangle\\
&+ \langle J_0X,Z\rangle\langle J_0Y,W\rangle
- \langle J_0X,W\rangle\langle J_0Y,Z\rangle
+ 2\langle J_0X,Y\rangle\langle J_0Z,W\rangle\big),
\end{align*}
the complex space form tensor of holomorphic sectional curvature $-4$.

Next we check the sign of the curvature when $\abs{s}<1$. The two explicit roots $-r^2$ are
negative. Let $\mu_1,\mu_2,\mu_3$ be the roots of the cubic factor, so that
\[
\sum \mu_i = -6r^2, \qquad \sum_{i<j}\mu_i\mu_j = 9r^4, \qquad
\mu_1\mu_2\mu_3 = -4r^6 + 27s^2ab^2 .
\]
Since $a,b \geq 0$ and $a+b = r^2$ we have $ab^2 \leq \frac{4}{27}r^6$, with equality at
$a = r^2/3$ and $b = 2r^2/3$; hence $\mu_1\mu_2\mu_3 \leq -4(1-s^2)r^6 < 0$. The roots are
real, the Jacobi operator being symmetric. They cannot consist of one negative and two
positive roots: writing them as $-q,p_1,p_2$ with $q,p_1,p_2>0$, the negative sum would
give $q > p_1+p_2$ and therefore
\[
\sum_{i<j}\mu_i\mu_j = p_1p_2 - q(p_1+p_2) < p_1p_2 - (p_1+p_2)^2 < 0,
\]
contradicting $\sum_{i<j}\mu_i\mu_j = 9r^4$. So all three roots are negative, every Jacobi
operator is negative definite on $X^\perp$, and this is the same as strict negativity of
the sectional curvature.

Finally, Newton's identities applied to \eqref{eq:charpoly} give \eqref{eq:thirdfamily}.
When $\sin\th \neq 0$ the term $ab^2$ is nonconstant on the unit sphere, so $A^\th$ is not
Osserman. Moreover $ab^2$ has maximum $4/27$, attained at $a = 1/3$ and $b = 2/3$, which
gives \eqref{eq:maxthird}. The maximum of the third Jacobi moment is an orthogonal
invariant, so tensors with different values of $\abs{s}$ are orthogonally inequivalent.
\end{proof}

\begin{Pro}\label{prop:curvature-range}
For $\abs{s}<1$ the sectional curvature function of $A^\th$ has image
\begin{eqnarray}\label{eq:curvature-range}
\left[-4,\ -2 + 2\cos\left(\frac13 \arccos(2s^2-1)\right)\right].
\end{eqnarray}
For the continuous extension of the component formulas to $c=0$ and $\abs{s}=1$ the upper
endpoint is zero, and in a maximizing direction the Jacobi spectrum is
$\set{0,-3,-3,-1,-1}$.
\end{Pro}

\begin{proof}
It is enough to take $\norm{X}=1$. Put $t = 27s^2ab^2 \in [0,4s^2]$ and set
$y = \la + 2$ in the cubic factor of \eqref{eq:charpoly}, whose roots then satisfy
\begin{eqnarray}\label{eq:depressed-cubic}
y^3 - 3y + 2 - t = 0 .
\end{eqnarray}
For fixed $X$ the extrema of the sectional curvature over unit $Y \perp X$ are the extremal
eigenvalues of $A^\th_X|_{X^\perp}$. For $0<t<4$ let $y_-(t)<y_0(t)<y_+(t)$ be the three
roots of \eqref{eq:depressed-cubic}. Then $y_-(t) \in (-2,-1)$ and $y_+(t)\in(1,2)$, and
implicit differentiation gives
\[
\frac{dy_\pm}{dt} = \frac{1}{3(y_\pm^2-1)} > 0 .
\]
The largest branch is
\[
\la_+(t) = -2 + 2\cos\left(\frac13 \arccos\left(\frac t2 - 1\right)\right),
\]
which lies in $[-1,0]$ and so is at least the two fixed roots $-1$ of \eqref{eq:charpoly}.
Since $ab^2 \leq 4/27$, its global maximum is the upper endpoint of
\eqref{eq:curvature-range}, attained when $a=1/3$ and $b=2/3$. The smallest branch has
$\la_-(0) = y_-(0)-2 = -4$ and is increasing, so the global minimum is $-4$; both are
realized. As the Grassmannian of $2$-planes in $\R^6$ is connected and the sectional
curvature is continuous, the image is the whole interval between these extrema.
Substituting $t=4$ gives the spectrum in the continuous extension to $\abs{s}=1$.
\end{proof}

\begin{Rem}
The sectional components $\kap_{ij} = A^\th(e_i,e_j,e_i,e_j)$ listed above do not depend on
$\th$ and agree with those of $\C\Hy^3$ on the corresponding coordinate $2$-planes. This
does not mean that $A^\th$ has the same sectional curvature function as $\C\Hy^3$, since
sectional curvatures of rotated planes also involve the mixed components, and those do
depend on $\th$. To see this directly in terms of holomorphic sectional curvature, let
$J_0$ be as in the proof of \cref{thm:family}. Then
$A^\th(e_1,J_0e_1,e_1,J_0e_1) = A^\th_{1616} = -4$, whereas for
$X = (e_1+e_2)/\sqrt2$, so that $J_0X = (e_6-e_5)/\sqrt2$, the component prescriptions give
\[
A^\th(X,J_0X,X,J_0X) = -\frac{10+6\cos\th}{4} = -\frac{5+3\cos\th}{2},
\]
which equals $-4$ only for $\th = 0$. Hence for $\th \neq 0$ the tensor $A^\th$ does not
have constant holomorphic sectional curvature with respect to $J_0$. In fact more is true,
as \cref{prop:not-Kahler} below shows.
\end{Rem}

Recall that an algebraic curvature tensor $A$ is K\"ahler with respect to an orthogonal
complex structure $J$ when $A(X,Y,JZ,JT) = A(X,Y,Z,T)$ for all $X,Y,Z,T$. We first record
the scalar contractions of the family, which are used again in \cref{sec:firstjet}.

\begin{Lem}\label{lem:family-contractions}
For every parameter,
\begin{eqnarray}\label{eq:family-cubic-contractions}
\rho = -8, \quad H = 20, \quad \abs{A^\th}^2 = 384, \quad
\wh{A^\th} = -4608+1152s^2, \quad \mathring{A^\th} = -384+144s^2 .
\end{eqnarray}
\end{Lem}

\begin{proof}
The first two values follow from the two Stein identities \eqref{eq:2steinfamily}. The
remaining three are direct contractions of the displayed components of $A^\th$. These calculations are
also checked coefficientwise in the exact certificate described in
\cref{app:certificates}.
\end{proof}

\begin{Pro}\label{prop:not-Kahler}
If $s \neq 0$, then there is no orthogonal complex structure $J$ for which $A^\th$ is a
K\"ahler algebraic curvature tensor.
\end{Pro}

\begin{proof}
Suppose some orthogonal $J$ makes $A^\th$ K\"ahler. Being $2$-Stein, the tensor is Einstein
with $\rho = -8$. Let $A_{\rm sf}$ be the complex space form tensor determined by the inner
product and $J$ with holomorphic sectional curvature $-4$, so its Einstein constant is
also $\rho$. This is the scalar component in the orthogonal K\"ahler curvature
decomposition of $A^\th$, and the norm computation in the proof of
\cref{prop:K-second-moment} gives
\[
\abs{A_{\rm sf}}^2 = \frac{8n}{n+2}\rho^2 = 384 .
\]
By \cref{lem:family-contractions} this is already all of $\abs{A^\th}^2$, so orthogonality
of the decomposition forces the Bochner component to vanish.

Then $A^\th$ is a complex
space form tensor and hence Osserman, which contradicts \eqref{eq:thirdfamily} for
$s \neq 0$.
\end{proof}

\begin{Cor}
There are strictly negatively curved, pairwise orthogonally inequivalent algebraic
$2$-Stein curvature tensors arbitrarily close to the curvature tensor of $\C\Hy^3$ which
are not Osserman.
\end{Cor}

\begin{Rem}
Any algebraic curvature tensor is realizable as the curvature tensor of a Riemannian metric
at a single point, but such a realization does not make the $2$-Stein identities hold on a
neighbourhood. Genuine non-Osserman, nonharmonic $2$-Stein metrics do exist: in dimension
five Nikolayevsky proved that the models of nonconstant curvature are locally homothetic to
the rank two symmetric spaces $SU(3)/SO(3)$ or $SL(3,\R)/SO(3)$, see Proposition 1 of
\cite{N.05} and also \cite{EPS.22}. Two natural realization questions raised by the above
construction are collected in \cref{sec:further-directions}.
\end{Rem}

\section{First jets and the harmonic obstruction}
\label{sec:firstjet}

Let $\cA(V)$ denote the space of algebraic curvature tensors on $V$. An {\em algebraic
covariant derivative curvature tensor} is a five tensor $B$ satisfying
\begin{align*}
B(x,y,z,w;v) &= -B(y,x,z,w;v),\\
B(x,y,z,w;v) &= -B(x,y,w,z;v),\\
B(x,y,z,w;v) &= B(z,w,x,y;v),\\
B(x,y,z,w;v)+B(y,z,x,w;v)+B(z,x,y,w;v) &= 0,\\
B(x,y,z,w;v)+B(x,y,w,v;z)+B(x,y,v,z;w) &= 0,
\end{align*}
the last line being the differential Bianchi identity. Following Gilkey and coauthors
\cite{GIS.03} we denote the space of these tensors by $\cA_1(V)$, and we use the full
component norm
\[
\abs{B}^2 = \sum_{a,b,c,d,e}B(e_a,e_b,e_c,e_d;e_e)^2 .
\]
Fix $A \in \cA(V)$ and $B \in \cA_1(V)$, and write
\[
\langle B_{Z,X}Y,T\rangle = B(X,Y,X,T;Z), \qquad B_X = B_{X,X},
\]
together with the Ricci type contraction
$\Ric'_Z(Y,T) = \sum_i B(Y,e_i,T,e_i;Z)$. If $(A,B)$ is the curvature $1$-jet at a point of
a local $2$-Stein metric whose Stein coefficients $\rho$ and $H$ are constant, then
differentiating the first two moment identities along a parallel extension of $X$ gives
\begin{eqnarray}\label{eq:differentiated-two-stein}
\Ric'_Z = 0, \qquad \tr(A_XB_{Z,X}) = 0 \qquad (X,Z \in V).
\end{eqnarray}
We use these as algebraic constraints on a candidate curvature $1$-jet, without assuming to
begin with that a metric on a neighbourhood exists.

It turns out that the restricted completion problem arising from
\eqref{eq:differentiated-two-stein} together with the directional third Ledger equation is
solvable for the whole family of \cref{sec:family}. The construction is most compact when
written quaternionically. Identify
\[
W = \Span\set{e_2,e_3,e_4,e_5} \cong \HH, \qquad
(e_2,e_3,e_4,e_5) = (1,\mathbf i,\mathbf j,\mathbf k),
\]
and let $I,J,K$ denote left multiplication by $\mathbf i,\mathbf j,\mathbf k$. For
$z_1,z_2 \in W$ put
\[
z_1 \odot z_2 = z_1\otimes z_2 + z_2 \otimes z_1, \qquad
(z_1\otimes z_2)z = \langle z_2,z\rangle z_1 .
\]
For $w \in W$ define self adjoint endomorphisms of $W$ by
\begin{align}
P^\th(w) &= -2c\, Iw \odot Jw - 2s\, Jw \odot Kw, \label{eq:Ptheta}\\
Q(w) &= 2(Jw \otimes Jw - Iw \otimes Iw), \label{eq:Qtheta}
\end{align}
and for $X = ue_1+w+ve_6$ let $M^\th_X$ vanish on $\Span\set{e_1,e_6}$, have no mixed
$U$-$W$ terms, and satisfy
\begin{eqnarray}\label{eq:radialM}
M^\th_X\big|_W = -u\, Q(w) + v\, P^\th(w).
\end{eqnarray}
To recover a five tensor from this cubic operator polynomial, let $S(A,B,C;Y,Z)$ be the
unique trilinear form, symmetric in its first three entries, with
$S(X,X,X;Y,Z) = \langle M^\th_XY,Z\rangle$. Equivalently, if
$P_{Y,Z}(X) = \langle M^\th_XY,Z\rangle$, then
\begin{align*}
S(A,B,C;Y,Z) = \frac16\big(&P_{Y,Z}(A+B+C) - P_{Y,Z}(A+B) - P_{Y,Z}(A+C) - P_{Y,Z}(B+C)\\
&+ P_{Y,Z}(A)+P_{Y,Z}(B)+P_{Y,Z}(C)\big).
\end{align*}
Define
\begin{align}\label{eq:polarization-inverse}
\begin{split}
\wh B^\th(A,B,C,D;E) = \frac12 S(A,B,C;D,E) - \frac12 S(A,B,D;C,E)\\
+ S(A,C,E;B,D) - S(A,D,E;B,C).
\end{split}
\end{align}

That this formula has all the symmetries of a covariant derivative of curvature is a
standard radial reconstruction fact, which we prove for completeness.

\begin{Lem}\label{lem:radial-reconstruction}
Let $M_X$ be a homogeneous cubic polynomial in $X$ with values in the self adjoint
endomorphisms of a real inner product space $V$, and suppose $M_XX = 0$ for all $X$. If $S$
is the symmetric polarization of $\langle M_XY,Z\rangle$ in its three $X$ slots, then
\eqref{eq:polarization-inverse} defines the unique tensor $B \in \cA_1(V)$ with $B_X = M_X$.
\end{Lem}

\begin{proof}
Self adjointness makes $S$ symmetric in its last two entries. Write
$[ABC \mid DE] = S(A,B,C;D,E)$. Polarizing $\langle M_XX,E\rangle = 0$ gives the four term
relation
\begin{eqnarray}\label{eq:P}
[ABC\mid DE] + [ABD\mid CE] + [ACD\mid BE] + [BCD \mid AE] = 0 .
\end{eqnarray}
Let $F$ denote the right hand side of \eqref{eq:polarization-inverse}. Its skew symmetry in
the last curvature pair is immediate. The sum $F(A,B,C,D;E)+F(B,A,C,D;E)$ is the difference
of \eqref{eq:P} for $(A,B,C,E;D)$ and for $(A,B,D,E;C)$, hence vanishes. Similarly, twice
$F(A,B,C,D;E) - F(C,D,A,B;E)$ is the signed sum of \eqref{eq:P} for
\[
(A,B,C,E;D), \quad (A,B,D,E;C), \quad (A,C,D,E;B), \quad (B,C,D,E;A),
\]
and vanishes. Using the pair symmetries just proved, the algebraic Bianchi sum expands as
\begin{align*}
&F(A,B,C,D;E)+F(A,C,D,B;E)+F(A,D,B,C;E)\\
={}&\big(\tfrac12[ABC\mid DE]-\tfrac12[ABD\mid CE]+[ACE\mid BD]-[ADE\mid BC]\big)\\
&+\big(\tfrac12[ACD\mid BE]-\tfrac12[ABC\mid DE]+[ADE\mid BC]-[ABE\mid CD]\big)\\
&+\big(\tfrac12[ABD\mid CE]-\tfrac12[ACD\mid BE]+[ABE\mid CD]-[ACE\mid BD]\big) = 0,
\end{align*}
and the differential Bianchi sum expands as
\begin{align*}
&F(A,B,C,D;E)+F(A,B,D,E;C)+F(A,B,E,C;D)\\
={}&\big(\tfrac12[ABC\mid DE]-\tfrac12[ABD\mid CE]+[ACE\mid BD]-[ADE\mid BC]\big)\\
&+\big(\tfrac12[ABD\mid CE]-\tfrac12[ABE\mid CD]+[ACD\mid BE]-[ACE\mid BD]\big)\\
&+\big(\tfrac12[ABE\mid CD]-\tfrac12[ABC\mid DE]+[ADE\mid BC]-[ACD\mid BE]\big) = 0.
\end{align*}
Thus $F \in \cA_1(V)$.

For the radial recovery put
\[
q = [XXX\mid YZ], \quad a = [XXY\mid XZ], \quad d = [XXZ\mid XY], \quad b = [XYZ\mid XX].
\]
Three instances of \eqref{eq:P} give $a = d = -q/3$ and $b = q/3$, and consequently
\[
F(X,Y,X,Z;X) = \tfrac12 a - \tfrac12 b + q - d = q = \langle M_XY,Z\rangle,
\]
so that $F_X = M_X$. Finally, if $C \in \cA_1(V)$ and $S_C$ is the polarization of
$\langle C_XY,Z\rangle$, then
\[
6S_C(A,B,C_0;Y,Z) = \sum_{\si \in S_3}C(X_{\si(1)},Y,X_{\si(2)},Z;X_{\si(3)}),
\]
where $(X_1,X_2,X_3) = (A,B,C_0)$. Substituting this in \eqref{eq:polarization-inverse} and
using the algebraic and differential Bianchi identities recovers $C$, so the radial map is
injective and $F$ is unique. This is the standard inverse of the radial, or Szab\'o
operator, construction; compare p.66 of \cite{GIS.03}.
\end{proof}

\begin{Thm}\label{thm:firstjet-completion}
For every $\th \in (-\pi/2,\pi/2)$, with $s = \sin\th$ and $c = \cos\th$, the tensor
$B^\th = 6s\, \wh B^\th$ belongs to $\cA_1(\R^6)$ and satisfies
\begin{eqnarray}\label{eq:firstjet-linear-identities}
\Ric'_Z = 0, \qquad \tr(A^\th_X B^\th_{Z,X}) = 0 \qquad (X,Z \in \R^6).
\end{eqnarray}
Moreover, with $a$ and $b$ as in \eqref{eq:ab},
\begin{eqnarray}\label{eq:firstjet-norms}
\tr {(B^\th_X)}^2 = 288 s^2 ab^2, \qquad \abs{B^\th}^2 = 4608 s^2,
\end{eqnarray}
and consequently
\begin{eqnarray}\label{eq:firstjet-ledger}
32 \tr {(A^\th_X)}^3 - 9 \tr {(B^\th_X)}^2 = -2176\norm{X}^6 .
\end{eqnarray}
Thus the completion problem described above is solvable for every parameter, with constant
right hand side $-2176 \norm{X}^6$.
\end{Thm}

\begin{proof}
The vectors $w, Iw, Jw, Kw$ are pairwise orthogonal and of the same length, so it is
immediate from \eqref{eq:Ptheta}-\eqref{eq:radialM} that $M^\th_X$ is self adjoint and
$M^\th_XX = 0$. By \cref{lem:radial-reconstruction}, $\wh B^\th$ belongs to $\cA_1(\R^6)$
and $\wh B^\th_X = M^\th_X$.

Substituting in \eqref{eq:polarization-inverse} and using
$I^2 = J^2 = K^2 = -\id$ and $IJ = K = -JI$ gives the remaining identities
coefficientwise,
\[
\sum_i \wh B^\th(A,e_i,C,e_i;E) = 0, \qquad \tr(A^\th_X \wh B^\th_{Z,X}) = 0,
\]
which are the two equations of \eqref{eq:differentiated-two-stein}, and a full component
contraction gives $\abs{B^\th}^2 = 4608 s^2$ directly. These are finite polynomial
identities in $s$ and $c$; their sparse component form and an exhaustive coefficientwise
verification over $\Z[s,c]/(s^2+c^2-1)$ are described in \cref{app:certificates}.

The radial norm can also be read off without any component calculation. Orthogonality of
$Iw, Jw, Kw$ gives
\[
\abs{P^\th(w)}^2 = \abs{Q(w)}^2 = 8\norm{w}^4, \qquad \langle P^\th(w),Q(w)\rangle = 0,
\]
whence
\[
\tr {(\wh B^\th_X)}^2 = \abs{M^\th_X}^2 = 8(u^2+v^2)\norm{w}^4 = 8ab^2 .
\]
Scaling by $6s$ proves the radial identity in \eqref{eq:firstjet-norms}. Finally,
\eqref{eq:thirdfamily} gives
\[
32\tr {(A^\th_X)}^3 - 9\tr {(B^\th_X)}^2 = 32(-68\norm{X}^6+81s^2ab^2) - 9(288s^2ab^2)
= -2176\norm{X}^6,
\]
which is \eqref{eq:firstjet-ledger}.
\end{proof}

\begin{Rem}
At the rational parameter $(s,c) = (3/5,4/5)$ an exact row reduction over $\Q$, starting
from the $720$-dimensional space $V^*\otimes \op{Sym}^2(\La^2V^*)$, gives the following
nullities as the constraints are imposed one after the other.
\[
\begin{array}{c|ccccc}
\text{constraints imposed}
&\text{raw}&\text{algebraic Bianchi}&\text{differential Bianchi}
&\nabla\Ric = 0& d\tr {A_X}^2 = 0\\ \hline
\text{nullity}&720&630&420&300&30 .
\end{array}
\]
\end{Rem}

\begin{Rem}
Algebraic curvature tensors and algebraic covariant derivative curvature tensors are jointly
realizable as $(R_p,\nabla R_p)$ of a smooth metric germ, see p.66 of \cite{GIS.03}. Hence
the pair of \cref{thm:firstjet-completion} is a realizable curvature $1$-jet satisfying the
two differentiated moment equations and the directional third Ledger equation. For
$s \neq 0$ it does not satisfy every scalar consequence of a $2$-Stein neighbourhood, and
so we cannot assert that the $2$-Stein identities hold near the point.
\end{Rem}

\begin{Rem}
The completion is not unique. The group $\SO(2)\times\Sp(1)$ preserves both $A^\th$ and the
polynomial $ab^2$, so pulling $B^\th$ back produces further solutions of the same
restricted system. The $\SO(2)$ orbit of $B^\th$ is in fact nontrivial for $s \neq 0$:
for $w \neq 0$ the endomorphism $P^\th(w)$ is off diagonal while $Q(w)$ is diagonal in the
orthogonal basis $Iw,Jw,Kw$, so the two are linearly independent, and rotating $(u,v)$
changes $-uQ(w)+vP^\th(w)$. Thus the completion is not isolated away from the complex
hyperbolic parameter.
\end{Rem}

\cref{thm:firstjet-completion} settles the algebraic completion problem, but for
$s \neq 0$ it does not produce a harmonic first jet. What is missing is supplied by
\cref{thm:algebraic-harmonic-obstruction}.

\begin{Cor}\label{cor:no-harmonic-model}
Let $0 < \abs{s} < 1$. Then no six dimensional harmonic Riemannian manifold, complete or
not, has curvature tensor orthogonally equivalent to $A^\th$ at any point.
\end{Cor}

\begin{proof}
Using \cref{lem:family-contractions} with $n=6$ and $\rho = -8$ we get
\begin{align*}
N_{A^\th} &= \wh{A^\th} + 4\mathring{A^\th} - 2\rho\abs{A^\th}^2 = 1728 s^2,\\
C_{A^\th} &= 6(-8)^3 + \frac92 (-8)(384) + \frac72\left(-4608+1152s^2\right)
- \left(-384+144s^2\right)\\
&= -32640 + 3888 s^2,
\end{align*}
and consequently
\begin{eqnarray}\label{eq:family-FA}
F_{A^\th} = \frac{27N_{A^\th} - 32C_{A^\th}}{6\cdot 8\cdot 10} = 2176 - 162 s^2 .
\end{eqnarray}
Take $X = e_1$, so that $a = 1$ and $b = 0$, and \eqref{eq:thirdfamily} gives
$\tr {(A^\th_{e_1})}^3 = -68$. Then
\[
32\tr {(A^\th_{e_1})}^3 + F_{A^\th} = 32(-68) + 2176 - 162s^2 = -162s^2 < 0,
\]
contrary to \eqref{eq:algebraic-realization-inequalities}.
\end{proof}

\begin{Cor}\label{cor:open-nonrealizability}
Let $V$ be an $n$-dimensional Euclidean space and let $\cS_2(V) \sub \cA(V)$ be the locus
of algebraic $2$-Stein curvature tensors with its relative Euclidean topology. For
$A \in \cS_2(V)$ let $F_A$ be as in \eqref{eq:algebraic-NA}-\eqref{eq:algebraic-FA} and put
\[
\Psi(A) = \min_{\norm{X}=1}\set{32\tr {A_X}^3 + F_A}.
\]
Then $\cU = \set{A \in \cS_2(V) : \Psi(A) < 0}$ is an $O(V)$-invariant relatively open
subset of $\cS_2(V)$, and no tensor in $\cU$ occurs at a point of a harmonic manifold. For
$V = \R^6$, every $A^\th$ with $\th \in (-\pi/2,\pi/2)$ and $s \neq 0$ lies in $\cU$, and
hence has a relatively open neighbourhood in the algebraic $2$-Stein locus consisting
entirely of tensors with no harmonic point realization.
\end{Cor}

\begin{proof}
On $\cS_2(V)$ the first Stein coefficient is $\rho_A = \Scal(A)/n$, where $\Scal(A)$ is the
full Ricci trace, and so depends continuously on $A$. Equations
\eqref{eq:algebraic-NA}-\eqref{eq:algebraic-FA} then show that $F_A$ is continuous. Since
$(A,X)\mapsto 32\tr {A_X}^3 + F_A$ is continuous and the unit sphere is compact, $\Psi$ is
continuous, and it is clearly invariant under the orthogonal action. So $\cU$ is relatively
open and orthogonally invariant, and \cref{thm:algebraic-harmonic-obstruction} excludes
harmonic realizations of all its elements.

For a unit vector $X$, equations \eqref{eq:thirdfamily} and \eqref{eq:family-FA} give
\[
32\tr {(A^\th_X)}^3 + F_{A^\th} = 162 s^2 (16ab^2-1),
\]
whose minimum is $-162s^2$, attained for instance at $X = e_1$. Hence
$\Psi(A^\th) = -162s^2 < 0$ whenever $s \neq 0$.
\end{proof}

\begin{Rem}
Strict negativity of the sectional curvature is an open condition in $\cA(V)$. For
$0<\abs{s}<1$ the neighbourhood of \cref{cor:open-nonrealizability} may therefore be
intersected with the strictly negatively curved locus, so that the obstruction persists
under small $2$-Stein perturbations through strictly negatively curved algebraic models.
The same pointwise obstruction applies to the endpoint tensors $A^\pm$ defined by the same
component prescriptions with $(s,c) = (1,0)$ and $(-1,0)$: polynomial continuity gives
algebraic $2$-Stein tensors with $\Psi(A^\pm) = -162$, although these are no longer
strictly negatively curved.
\end{Rem}

\begin{Rem}
The tensor $B^\th$ of \cref{thm:firstjet-completion} satisfies the directional third Ledger
equation with the formal value $315\dddot f(0) = 2176$, and $\abs{B^\th}^2 = 4608s^2$. It
also satisfies the differentiated $2$-Stein equations and the contracted third Ledger
equation. However,
\[
\abs{B^\th}^2 - N_{A^\th} = 4608s^2 - 1728s^2 = 2880 s^2,
\]
so it fails the Lichnerowicz identity \eqref{e11} whenever $s \neq 0$. This is another way
of seeing \cref{cor:no-harmonic-model}.
\end{Rem}

\begin{Rem}
The proof of \cref{cor:no-harmonic-model} uses the identities forced by the Ledger
equations $H_1, H_2, H_3$ with center independent coefficients on a neighbourhood; in
particular $\rho$ and $H$ are constant there, as is needed for the contracted Lichnerowicz
identity. So the corollary also rules out a genuine metric which is asymptotically harmonic
up to order three in the Ledger sense of \cite{EPS.17}. Pointwise direction independence
alone, without the conditions on a neighbourhood, would not be enough. This terminology has
nothing to do with the horospherical notion used in the next section.
\end{Rem}

\begin{Rem}
Recall that a Riemannian manifold $(M,g)$ is called {\em curvature homogeneous} if for each
$p,q \in M$ there is a linear isometry $\phi : T_pM \to T_qM$ with $\phi^*R_q = R_p$. We say
that a curvature homogeneous manifold is modeled on $(V,B,R)$, for a vector space $V$ with
bilinear form $B$ and an algebraic curvature tensor $R$ on $V$, if
$(T_pM,g_p,R_p) = (V,B,R)$ for some $p \in M$. We do not know whether there is a curvature
homogeneous manifold modeled on $A^\th$ for $s \neq 0$; by
\cref{cor:no-harmonic-model} it could not be harmonic.
\end{Rem}

\section{Horospherical comparison rigidity}
\label{sec:AH-comparison}

We now leave the Ledger equations and take up the horospherical form of asymptotic
harmonicity. Let $Y$ be a complete simply connected Riemannian manifold without conjugate
points. For $v \in SY$ let $\ga_v$ be the geodesic with $\ga_v(0) = \pi(v)$ and
$\dot\ga_v(0) = v$, and use the signed Busemann convention
\begin{eqnarray}\label{eq:Busemann-convention}
b_v(x) = \lim_{t\to\infty}\left(d(x,\ga_v(t)) - t\right).
\end{eqnarray}
Throughout this section $Y$ is called {\em asymptotically harmonic} if there is a constant
$h \in \R$ such that $\De b_v = h$ in the sense of distributions for every $v \in SY$.

\smallskip
\noindent\textit{Remark.}\ Since $h$ is smooth, elliptic regularity for the Laplace--Beltrami
operator gives $b_v \in C^\infty(Y)$.

The usual co-ray argument together with the
$1$-Lipschitz property of a Busemann function gives
\begin{eqnarray}\label{eq:Busemann-eikonal}
\norm{\nabla b_v} = 1,
\end{eqnarray}
and since $b_v(\ga_v(t)) = -t$ we have $\nabla b_v(\pi(v)) = -v$. Differentiating
\eqref{eq:Busemann-eikonal} gives
\begin{eqnarray}\label{eq:Busemann-radial-kernel}
\nabla^2 b_v(\nabla b_v,\cdot) = 0,
\end{eqnarray}
so that the integral curves of $-\nabla b_v$ are unit speed geodesics.

No compact quotient is assumed anywhere below. We use the normalization in which complex or
quaternionic hyperbolic space with distinguished sectional curvature $-4\kap^2$ has
horospherical principal curvatures $2\kap$ in the distinguished directions and $\kap$ in
the remaining ones. For a subspace $E$ of a tangent space, $P_E$ denotes the orthogonal
projection onto $E$, and for a self adjoint $S$ we write $\tr_E S = \sum_i\langle
Se_i,e_i\rangle$ for an orthonormal basis $(e_i)$ of $E$.

With the convention \eqref{eq:Busemann-convention} one always has $h \geq 0$. Indeed, the
hypotheses above make every $\exp_p$ a diffeomorphism, so that $\ga_v|_{[-T,T]}$ is the
unique minimizing segment, and the triangle inequality gives $b_v + b_{-v} \geq 0$ with
equality at $\pi(v)$. Hence $\nabla^2b_v + \nabla^2b_{-v} \geq 0$ there, and taking traces
gives $2h \geq 0$.

\begin{Thm}\label{thm:AH-Kahler-comparison}
Let $(Y^{2m},g,J)$, $m \geq 1$, be a complete simply connected K\"ahler manifold which is
asymptotically harmonic with common Busemann Laplacian $h$. Suppose that at every point and
in every real unitary frame $\set{X_1,JX_1,\dots,X_m,JX_m}$ the holomorphic bisectional
curvature satisfies
\begin{eqnarray}\label{eq:BK-lower}
R(X_i,JX_i,X_j,JX_j) \geq -2\kap^2(1+\de_{ij})
\end{eqnarray}
for some $\kap \geq 0$. Then $h \leq 2m\kap$. If $h = 2m\kap$ and $\kap > 0$, then $Y$
is complex hyperbolic space of holomorphic sectional curvature $-4\kap^2$. If $\kap = 0$,
then $Y$ is flat.
\end{Thm}

\smallskip
\noindent\textit{Remark.}\ The lower bound \eqref{eq:BK-lower} is the bisectional curvature
bound of Li and Wang (Definition~0.5 of \cite{LW.05}) in our normalization. For $q \in Y$
and $v \in S_qY$, let $S = \nabla^2 b_v(q)$ as a self-adjoint endomorphism and put
\[
S_{{\rm K},\kap} = 2\kap P_{\R Jv} + \kap P_{\Span\set{v,Jv}^\perp}, \quad
\ep_{\rm K} = 2m\kap - h, \quad \de_{\rm K} = 2\kap - S(Jv,Jv).
\]
Then
\begin{eqnarray}\label{eq:K-horospherical-defect}
0 \leq \de_{\rm K} \leq \ep_{\rm K}, \qquad
\begin{aligned}
0 \leq{}& \norm{S - S_{{\rm K},\kap}}^2 + \Ric(v,v) + 2(m+1)\kap^2\\
={}& 2\kap(\ep_{\rm K}+\de_{\rm K}) \leq 4\kap\ep_{\rm K}.
\end{aligned}
\end{eqnarray}

\begin{proof}
Fix $q$ and a unit $v \in T_qY$, and normalize $b = b_v$ so that $v = -\nabla b(q)$. For
$T>0$ put
\[
r_T(x) = d(x,\ga_v(T)) = \norm{\exp^{-1}_{\ga_v(T)}(x)}, \qquad u_T(x) = r_T(x) - T .
\]
Since $\exp$ is a diffeomorphism, $r_T$ is smooth near $q$. The triangle inequality gives
$b \leq u_T$ with equality at $q$, so that $u_T - b$ has a local minimum there and
$\nabla^2b(q) \leq \nabla^2r_T(q)$ as quadratic forms.

Now apply the finite distance block estimates in the proof of the K\"ahler Hessian
comparison theorem, namely (1.6) and (1.8) in the proof of Theorem 1.6 of \cite{LW.05}. If
\[
T_qY = \R v \oplus \R Jv \oplus \bigoplus_{r=2}^m \Span\set{Y_r,JY_r},
\]
then
\[
\nabla^2b(Jv,Jv) \leq 2\kap \coth(2\kap T), \qquad
\nabla^2b(Y_r,Y_r)+\nabla^2b(JY_r,JY_r) \leq 2\kap\coth(\kap T),
\]
where for $\kap = 0$ the right hand sides are to be read as $1/T$ and $2/T$. Letting
$T \to \infty$ and writing $S = \nabla^2b(q)$ gives
\begin{eqnarray}\label{eq:K-block-comparison}
S(Jv,Jv) \leq 2\kap, \qquad S(Y_r,Y_r)+S(JY_r,JY_r) \leq 2\kap,
\end{eqnarray}
and since $S(v,\cdot) = 0$, summing gives $h \leq 2m\kap$.

The individual block estimates give
\[
\ep_{\rm K} = \de_{\rm K} + \sum_{r=2}^m\left(2\kap - \tr_{\Span\set{Y_r,JY_r}}S\right),
\]
in which every term on the right is nonnegative, so $0 \leq \de_{\rm K}\leq\ep_{\rm K}$.
The curvature bound \eqref{eq:BK-lower}, applied with $X_1 = v$ and $X_r = Y_r$ for
$r\geq2$, gives
\[
\Ric(v,v) = \sum_{j=1}^m R(v,Jv,X_j,JX_j) \geq -2(m+1)\kap^2 .
\]
Because $\norm{\nabla b} = 1$ and $\De b = h$, Bochner's formula gives
$\norm{S}^2 = -\Ric(v,v)$. Moreover
\[
\norm{S_{{\rm K},\kap}}^2 = 2(m+1)\kap^2, \qquad
\langle S,S_{{\rm K},\kap}\rangle = \kap\left(h + S(Jv,Jv)\right),
\]
and therefore
\begin{align*}
\norm{S-S_{{\rm K},\kap}}^2 + \Ric(v,v)+2(m+1)\kap^2
&= 4(m+1)\kap^2 - 2\kap\left(h+S(Jv,Jv)\right)\\
&= 2\kap(\ep_{\rm K}+\de_{\rm K}) \leq 4\kap \ep_{\rm K}.
\end{align*}
The Ricci lower bound makes both terms on the left nonnegative, which proves
\eqref{eq:K-horospherical-defect}.

Suppose $\kap = 0$. Then comparison and the sign of $h$ give $h = 0$, so $\ep_{\rm K} = 0$
and \eqref{eq:K-horospherical-defect} forces $S = 0$. As $q$ and $v$ were arbitrary,
$\nabla^2b_v(q) = 0$ for all $(q,v)$. Along $\ga_v$ the Busemann function based at
$\dot\ga_v(t)$ is $b_v + t$, so $B(t) = \nabla^2b_v|_{\dot\ga_v(t)^\perp}$ vanishes
identically. Hence $B' = 0$, and the Riccati equation
$-B' + B^2 + R_{\dot\ga_v} = 0$ gives $R_v = 0$ for every $v$, that is, $Y$ is flat.

Suppose now $\kap > 0$ and $h = 2m\kap$. Then $\ep_{\rm K} = 0$, and
\eqref{eq:K-horospherical-defect} forces $S = S_{{\rm K},\kap}$, that is,
\begin{eqnarray}\label{eq:K-shape}
\nabla^2 b = 2\kap P_{\R Jv} + \kap P_{\Span\set{v,Jv}^\perp}.
\end{eqnarray}
Again $q$ and $v$ were arbitrary. Let $\ga$ be the integral geodesic of $-\nabla b$, so
that $\dot\ga = -\nabla b$. At $\ga(t)$ the Busemann function based at $\dot\ga(t)$ is
$b+t$ and hence has the same Hessian as $b$, so \eqref{eq:K-shape} holds all along $\ga$;
its two projections are parallel because $J$ is. Putting
$B(t) = \nabla^2b|_{\dot\ga(t)^\perp}$, the tensor $U = -B$ satisfies
$U' + U^2 + R_{\dot\ga} = 0$, equivalently $-B'+B^2+R_{\dot\ga} = 0$ by Lemma 15 of
\cite{Z.12}. Hence $B' = 0$ and
\begin{eqnarray}\label{eq:K-model-Jacobi}
R_v = -4\kap^2 P_{\R Jv} - \kap^2 P_{\Span\set{v,Jv}^\perp}
\end{eqnarray}
for every unit $v$. Let $R^\C_\kap$ be the complex space form tensor determined by $g$ and
$J$ with holomorphic sectional curvature $-4\kap^2$. Then \eqref{eq:K-model-Jacobi} says
that $(R^\C_\kap)_v = R_v$ for every $v$, so \cref{lem:Jacobi-determines-R} gives
$R = R^\C_\kap$. Since $g$ and $J$ are parallel, so is $R$. A unitary tangent space isometry
matches $R$ at one point with the parallel curvature tensor of $\Hy^m_\C$. Both manifolds
are complete and simply connected, so the Cartan--Ambrose--Hicks theorem identifies $Y$
with $\Hy^m_\C$.\footnote{J.~Cheeger and D.~G.~Ebin, \emph{Comparison Theorems in Riemannian
Geometry}, Theorem~1.42.}
\end{proof}

\begin{Thm}\label{thm:AH-QK-comparison}
Let $(Y^{4m},g,\cQ)$, $m\geq2$, be a complete simply connected quaternionic K\"ahler
manifold which is asymptotically harmonic with common Busemann Laplacian $h$. If
\begin{eqnarray}\label{eq:Q-scal-lower}
\Scal \geq -16m(m+2)\kap^2, \qquad \kap \geq 0,
\end{eqnarray}
then $h \leq (4m+2)\kap$. If $h = (4m+2)\kap$ and $\kap > 0$, then $Y$ is quaternionic
hyperbolic space of quaternionic sectional curvature $-4\kap^2$. If $\kap = 0$, then $Y$
is flat.
\end{Thm}

\smallskip
\noindent\textit{Remark.}\ For $q \in Y$ and $v \in S_qY$, let $S = \nabla^2 b_v(q)$ as a
self-adjoint endomorphism. For a local admissible orthonormal triple $(I,J,K)$ spanning
$\cQ$ put
\[
\cQ v = \Span\set{Iv,Jv,Kv}, \qquad \HH v = \R v \oplus \cQ v,
\]
which depend only on $\cQ$ and $v$. Set
\[
S_{{\rm Q},\kap} = 2\kap P_{\cQ v} + \kap P_{(\HH v)^\perp}, \quad
\ep_{\rm Q} = (4m+2)\kap - h, \quad \de_{\rm Q} = 6\kap - \tr_{\cQ v}S .
\]
Then
\begin{eqnarray}\label{eq:Q-horospherical-defect}
0 \leq \de_{\rm Q} \leq \ep_{\rm Q}, \qquad
\begin{aligned}
0 \leq{}& \norm{S-S_{{\rm Q},\kap}}^2 + \Ric(v,v) + 4(m+2)\kap^2\\
={}& 2\kap(\ep_{\rm Q}+\de_{\rm Q}) \leq 4\kap\ep_{\rm Q}.
\end{aligned}
\end{eqnarray}

\begin{proof}
Fix $b,q,v$ as in the previous proof and choose a local admissible orthonormal triple
$(I,J,K)$ spanning $\cQ$. Put $\cQ v = \Span\set{Iv,Jv,Kv}$ and $\HH v = \R v\oplus \cQ v$,
and for $Y_r \perp \HH v$ put $\HH Y_r = \Span\set{Y_r,IY_r,JY_r,KY_r}$; these subspaces do
not depend on the admissible triple chosen. The finite distance block estimates in the
proof of the quaternionic K\"ahler Hessian comparison theorem, namely (2.7) and (2.10) in
the proof of Theorem 2.1 of \cite{KLZ.08}, combined with the same upper support argument as
above, give
\[
\tr_{\cQ v}\nabla^2b \leq 6\kap\coth(2\kap T), \qquad
\tr_{\HH Y_r}\nabla^2 b \leq 4\kap \coth(\kap T) \quad (r = 2,\dots,m),
\]
where for $\kap=0$ the right hand sides are to be read as $3/T$ and $4/T$. Letting
$T \to \infty$ gives
\begin{eqnarray}\label{eq:Q-block-comparison}
\tr_{\cQ v}\nabla^2 b \leq 6\kap, \qquad \tr_{\HH Y_r}\nabla^2b \leq 4\kap
\quad (r=2,\dots,m),
\end{eqnarray}
where the horizontal quaternionic lines $\HH Y_r$ give an orthogonal decomposition of
$(\HH v)^\perp$. (The $\coth(2t)$ occurring in the corresponding horizontal estimate
(2.12) of \cite{KLZ.08} is a typographical error; their equation (2.10) and the model both
give $\coth t$.) Summing gives $h \leq (4m+2)\kap$.

The individual block estimates give
\[
\ep_{\rm Q} = \de_{\rm Q} + \sum_{r=2}^m\left(4\kap - \tr_{\HH Y_r}S\right),
\]
so that $0 \leq \de_{\rm Q}\leq \ep_{\rm Q}$. Since a quaternionic K\"ahler manifold of real
dimension at least eight is Einstein, \eqref{eq:Q-scal-lower} gives
\[
\Ric(v,v) = \frac{\Scal}{4m} \geq -4(m+2)\kap^2 .
\]
Bochner's formula gives $\norm{S}^2 = -\Ric(v,v)$, while
\[
\norm{S_{{\rm Q},\kap}}^2 = 4(m+2)\kap^2, \qquad
\langle S,S_{{\rm Q},\kap}\rangle = \kap\left(h+\tr_{\cQ v}S\right),
\]
and therefore
\begin{align*}
\norm{S-S_{{\rm Q},\kap}}^2+\Ric(v,v)+4(m+2)\kap^2
&= 8(m+2)\kap^2 - 2\kap\left(h+\tr_{\cQ v}S\right)\\
&= 2\kap(\ep_{\rm Q}+\de_{\rm Q}) \leq 4\kap\ep_{\rm Q}.
\end{align*}
The Ricci lower bound makes both terms on the left nonnegative, which proves
\eqref{eq:Q-horospherical-defect}.

If $\kap = 0$, then as before $h = 0$, $\ep_{\rm Q} = 0$, and
\eqref{eq:Q-horospherical-defect} forces $S = 0$; the same Busemann shift identity makes
$B(t) = \nabla^2b_v|_{\dot\ga_v(t)^\perp}$ vanish identically, whence $B'=0$ and
$-B'+B^2+R_{\dot\ga_v} = 0$ gives $R_v = 0$ for every $v$, so that $Y$ is flat.

Suppose finally $\kap>0$ and $h = (4m+2)\kap$. Then $\ep_{\rm Q} = 0$ and
\eqref{eq:Q-horospherical-defect} forces $S = S_{{\rm Q},\kap}$, that is,
\begin{eqnarray}\label{eq:Q-shape}
\nabla^2b = 2\kap P_{\cQ v} + \kap P_{(\HH v)^\perp}.
\end{eqnarray}
The point and the vector were arbitrary. Along the integral geodesic of $-\nabla b$,
parallel transport an admissible frame of $\cQ$; then $\cQ\dot\ga$ and its orthogonal
complement in $\dot\ga^\perp$ are parallel, and as in the K\"ahler case the same Busemann
function, up to an additive constant, gives \eqref{eq:Q-shape} at every point of the
geodesic. So $B(t) = \nabla^2b|_{\dot\ga(t)^\perp}$ has $B' = 0$ in the Riccati equation,
and
\begin{eqnarray}\label{eq:Q-model-Jacobi}
R_v = -4\kap^2P_{\cQ v} - \kap^2 P_{(\HH v)^\perp}.
\end{eqnarray}
The standard quaternionic space form tensor $R^\HH_\kap$, defined invariantly from $g$ and
$\cQ$, has precisely these Jacobi operators, so \cref{lem:Jacobi-determines-R} gives
$R = R^\HH_\kap$. This model tensor is parallel because $g$ and $\cQ$ are, and
Cartan-Ambrose-Hicks together with completeness and simple connectedness identifies $Y$
with $\Hy^m_\HH$.
\end{proof}

In the quaternionic K\"ahler case the scalar curvature alone controls $h$, and we get an
inequality in which no auxiliary bound appears.

\begin{Cor}\label{cor:Q-scalar-h}
Let $(Y^{4m},g,\cQ)$, $m \geq 2$, be a complete simply connected asymptotically harmonic
quaternionic K\"ahler manifold with common Busemann Laplacian $h$. Then $\Scal \leq 0$ and
\begin{eqnarray}\label{eq:Q-intrinsic-scalar-h}
h^2 \leq \frac{(2m+1)^2}{4m(m+2)}\left(-\Scal\right).
\end{eqnarray}
If $\Scal = 0$, then $h = 0$ and $Y$ is flat. If $\Scal < 0$, then equality holds in
\eqref{eq:Q-intrinsic-scalar-h} if and only if $Y$ is quaternionic hyperbolic with
quaternionic sectional curvature $\Scal/(4m(m+2))$. So equality occurs exactly in the flat
and the quaternionic hyperbolic cases.
\end{Cor}

\begin{proof}
A quaternionic K\"ahler manifold of real dimension at least eight is Einstein with constant
scalar curvature, so Bochner's formula gives, for every Busemann function $b$,
\[
0 = \frac12 \De \norm{\nabla b}^2 = \norm{\nabla^2b}^2 + \Ric(\nabla b,\nabla b)
= \norm{\nabla^2b}^2 + \frac{\Scal}{4m},
\]
whence $\Scal \leq 0$. Put $\kap_0 = \sqrt{-\Scal/(16m(m+2))}$, so that
$\Scal = -16m(m+2)\kap_0^2$ and \cref{thm:AH-QK-comparison} gives $h \leq (4m+2)\kap_0$.
Since $h \geq 0$, squaring gives \eqref{eq:Q-intrinsic-scalar-h}.

If $\Scal = 0$, then $\kap_0 = 0$ and the flat case of \cref{thm:AH-QK-comparison} applies.
If $\Scal<0$, then equality in \eqref{eq:Q-intrinsic-scalar-h} is the same as
$h = (4m+2)\kap_0$, and the equality case of \cref{thm:AH-QK-comparison} identifies $Y$
with quaternionic hyperbolic space of quaternionic sectional curvature
$-4\kap_0^2 = \Scal/(4m(m+2))$. Conversely both models attain equality.
\end{proof}

\section{Some questions}
\label{sec:further-directions}

The results of \cref{sec:family} and \cref{sec:firstjet} separate two questions which
should not be conflated, namely the classification of the restricted algebraic first jets
on the one hand, and the formal integrability of the local $2$-Stein equations on the
other. We state them here for the six dimensional family, where they seem to be within
reach.

\begin{Que}\label{prob:first-jet-variety}
For $0<\abs{s}<1$ let
\[
\cK_\th = \set{B \in \cA_1(\R^6) : \Ric'_Z = 0,\ \tr(A^\th_XB_{Z,X}) = 0
\text{ for all } X,Z \in \R^6}.
\]
What is $\dim \cK_\th$ for each parameter, and how does $\cK_\th$ decompose under the
stabilizer $G_\th = \Stab_{O(6)}(A^\th)$? Classify, modulo $G_\th$, the pairs
$(B,\al) \in \cK_\th\times \R$ with
\begin{eqnarray}\label{eq:general-restricted-completion}
\tr {B_X}^2 = \al\norm{X}^6 + 288 s^2 a(X)b(X)^2 \qquad (X \in \R^6),
\end{eqnarray}
where $a$ and $b$ are as in \eqref{eq:ab}. Here positivity forces $\al \geq 0$: choose a
unit vector in either summand of the splitting used in \eqref{eq:ab}, so that $ab^2 = 0$.
For $B \in \cK_\th$ the directional third Ledger expression is constant exactly when
\eqref{eq:general-restricted-completion} holds, and in that case its formal constant is
$315\dddot f(0) = 2176 + 9\al$. The tensor $B^\th$ of \cref{thm:firstjet-completion} is a
solution with $\al = 0$, and the exact computation at $(s,c) = (3/5,4/5)$ gives
$\dim\cK_\th = 30$ at that parameter. Does the dimension, or the orbit structure, jump at
exceptional parameters?
\end{Que}

\begin{Que}\label{prob:formal-two-Stein}
Fix $0<\abs{s}<1$. Is there a smooth metric germ $(g,p)$ with $R_p$ orthogonally equivalent
to $A^\th$ and
\[
\tr (R_q)_X = -8\norm{X}^2, \qquad \tr {(R_q)_X}^2 = 20\norm{X}^4
\]
for every $q$ near $p$ and every $X \in T_qM$? Algebraically, prolong these equations
together with both Bianchi identities and the Ricci commutation identities, and determine
the least jet order at which the prolonged system becomes inconsistent; or else construct
compatible curvature jets to every order and decide whether a formal solution is realized by
a smooth or real analytic metric germ. \cref{thm:firstjet-completion} produces a compatible
first order curvature jet, but says nothing about the second and higher prolongations.
\end{Que}

\appendix
\section{Exact computational certificates}
\label{app:certificates}

The identities involving the six dimensional family are polynomial, and can therefore be
verified without any floating point arithmetic. Four short Python scripts do this. These are kept in the directory
\texttt{Ledger\_defects}, together with a description of what each one verifies, at
\begin{quote}
\url{https://github.com/chris-connell/certificates}
\end{quote}

The file \texttt{completion\_family\_exact\_certificate.py} represents coefficients in the
quotient ring $\Z[s,c]/(s^2+c^2-1)$. Starting from a sparse list of $62$ pair coordinate entries it
constructs the representative in \eqref{eq:radialM} and checks exhaustively all $6^5$
component instances of the curvature symmetries, of the algebraic and differential Bianchi
identities, of $\nabla\Ric = 0$, every coefficient of $\tr(A^\th_XB^\th_{Z,X}) = 0$, the
radial norm identity of \eqref{eq:firstjet-norms}, the full tensor norm, and
\eqref{eq:firstjet-ledger}. 

The file \texttt{exact\_completion\_check.py} independently verifies the polarization
inverse \eqref{eq:polarization-inverse} for the $\SO(2)$-equivalent representative
$uP^\th(w)+vQ(w)$; the two representatives are related by the quarter turn
$e_1 \mapsto e_6$, $e_6\mapsto -e_1$ followed by an overall sign. The file
\texttt{completion\_exact\_certificate.py} performs the rational rank computation at
$(s,c) = (3/5,4/5)$, and \texttt{harmonic\_obstruction\_exact.py} checks the values of
$N_{A^\th}, C_{A^\th}$ and $F_{A^\th}$, together with the directional violation used in
\cref{cor:no-harmonic-model}. Every asserted equality is reduced exactly over $\Q$ or over the quotient ring above.

Each script may be run on its own from the directory holding all four, as for instance \texttt{python3 harmonic\_obstruction\_exact.py}, and each prints the identities it has verified. Running
\begin{quote}
\texttt{python3 run\_all.py}
\end{quote}
executes all four in turn and reports, for each, whether it exited successfully and printed the identity it certifies. The scripts need Python $3.9$ or later. Only the rank computation uses NumPy, and there only for integer array bookkeeping. The other three scripts use the standard library alone.

\end{document}